\documentclass[25pt]{article}  
\usepackage{graphicx}
\usepackage{amsthm}
\usepackage{amssymb}
\usepackage{amsmath}
\usepackage[hidelinks]{hyperref}

\newtheorem{theorem}{Theorem}[section]
\newtheorem{proposition}{Proposition}[section]
\newtheorem{corollary}{Corollary}[section]

\newtheorem{definition}{Definition}[section]
\newtheorem{question}{Question}[section]
\newtheorem{remark}{Remark}[section]
\newtheorem{notation}{Notation}[section]
\newtheorem{example}{Example}[section]
\newtheorem{answer}{Answer} [section]

\begin{document}

\title{On the half-Conway polynomial of knots admitting a projection with the amphichiral splitting property}

\author{%
  Antonio F. Costa\thanks{Partially supported by PID2023-152822NB-I00.}\\
  {\small\href{mailto:acosta@mat.uned.es}{\nolinkurl{acosta@mat.uned.es}}}
  \and
  Cam Van Quach-Hongler\\
  {\small\href{mailto:cam.quach@unige.ch}{\nolinkurl{cam.quach@unige.ch}}}
}

\maketitle

\begin{abstract}
We consider a strongly negative amphichiral knot with a diagram in which the involution is visible. Suppose that a circle on the projection sphere passes through the two fixed points of the involution, meets the diagram in just two further points, and divides it into two tangles exchanged by the involution. This is the Type II case of the amphichiral splitting property. We place a chosen fixed point at infinity and draw the oriented knot from left to right. Closing the four ends of the right-hand tangle in the two standard ways (numerator and denominator) gives a knot and a two-component link. We prove that the sum of their Conway polynomials is the half-Conway polynomial of Boyle and Chen. Moreover, the linking number of the two-component closure equals the half-linking number of the original directed knot. The proof uses the equivariant skein
relation and a factorization of the ordinary Conway polynomial.
\end{abstract}


\section{Introduction}
Hartley and Kawauchi showed that the Conway polynomial  $\nabla_K(z)$ of a strongly negative amphichiral (SNA for short) knot $K$ in $S^3$ splits as $\nabla_K(z)=f(z) f(-z)$ for some polynomial $f(z)$ with integer coefficients (\cite{haka}). Let \(\rho\) be an involution of \((S^3,K)\) realizing the strong negative amphichirality of \(K\), and fix an orientation of \(K\). For the resulting oriented pair \((K,\rho)\), the half-Conway polynomial \(\nabla_{K,\rho}(z)\) of Boyle and Chen [1] gives a distinguished choice of the factor \(f(z)\) in the above factorization. They obtain this polynomial by normalizing the Alexander polynomial of the quotient of the knot exterior by \(\rho\). \\
In this note, we focus on a class of prime oriented SNA knots that are equipped with an ASP projection (ASP stands for ``\textbf{amphichiral splitting property}"). An ASP projection $\Pi$ (a Type II projection on Fig. 5) has its involution $\rho$ visible on $\Pi$ with a $\rho$-invariant Conway circle $\gamma$; this means that the projection $\Pi$ is split by $\gamma$ into two \textbf{primary tangles}.\\
Let $K$ be a knot in $S^3$ with a Type II projection. For a directed Type II diagram, let $\Gamma$ denote its right primary tangle, with the convention of Section 4.4. Let $\Gamma^{\rm N} (z)$ and $\Gamma^{\rm D}(z)$ be the Conway polynomials of the numerator $\rm N(\Gamma)$ and the denominator D$(\Gamma)$ of $\Gamma$, respectively.
We show that the half-Conway polynomial $\nabla_{ K,\rho}(z)$ of $(K,\rho)$ is
related to $\Gamma^{\rm N} (z)$ and $\Gamma^{\rm D}(z)$ in such a way that:
$$\nabla_{ K,\rho}(z)=\Gamma^{\rm N} (z)+ \Gamma^{\rm D}(z)$$

For a Type II ASP projection of an SNA knot $(K, \rho)$, we denote by ${\rm lk} (k_1,k_2)$ the usual linking number of the two-component link $l_\rho=(k_1,k_2)$ (obtained from one of the two closures of $\Gamma$).
We show that the \textbf{half-linking number} of $(K, \rho)$ ( that is a concept introduced by Boyle and Chen \cite{boch}) is equal to the linking number ${\rm lk} (k_1,k_2)$. 

For Type I ASP projections, the same tangle construction yields a factorization of the ordinary Conway polynomial.

\section{Marked 4-tangles and their closures}

Since we are dealing with ASP projections that are sums of (primary tangles), let us recall some notions of combinatorics of tangles. 

By an oriented 4-tangle $T$, we mean a pair $(B, t)$ where $B$ is a 3-ball and $t$ is an oriented 1-submanifold properly embedded in $B$, such that $\partial B^3 \cap t$ consists of 4 fixed points called NE, NW, SW and SE.\\
Two oriented tangles $T=(B, t)$ and $T'=(B, t')$ are isotopic if there is an isotopy of the 3-ball sending $t$ on $t'$ while keeping $\partial B$ fixed.

Let $\rm T=(B, t)$ be an oriented tangle. The closures of $\rm T$, as illustrated in Figure 1, are called the numerator $\rm N(T)$ and the denominator $\rm D(T)$. The numerator $\rm N(T)$ is obtained by connecting NW to NE and SW to SE, while the denominator $\rm D(T)$ is obtained by connecting NW to SW and NE to SE; these connections are simple arcs lying outside $\rm T$. We require that the orientation of the closures be compatible with that of the manifold $t$ of $\rm T$. This requirement implies that the closures may not be defined. 

An oriented tangle $\rm T$ is \textbf{marked} if and only if both closures of $\rm T$ are well-defined. Consequently, the orientation of the arcs at the NE, NW, SW and SE ends of a marked tangle alternates. Without loss of generality, we consider the points NE and SW to be entrances and NW and SE to be exits.\\

\textbf{The tangles mentioned in the article are marked and do not contain loops}. These tangles are said to be \textbf{($*$)-tangles}.

\begin{remark} Let $\rm T$ be a ($*$)-tangle. It' s clear that if one closure of $\rm T$ is a knot, the other is a 2-component link, and vice versa. The closures of $\rm T$ are isotopy invariants of $\rm T$. This simple observation implies that the Conway polynomials $\nabla_{\rm N(T)}(z)$ and $\nabla_{\rm D(T)}(z)$ are invariants of the tangle $\rm T$.
\end{remark}

We have then:
\begin{proposition}
Let $\rm T$ be a ($*$)-tangle. Then, the  polynomials
\begin{equation}
\nabla_{\rm N(T)}(z) \pm \nabla_{\rm D(T)}(z)
\end{equation}
are polynomial invariants of $\rm T$.
\end{proposition}

\begin{figure}[h!]
\begin{center}
\includegraphics[scale=.3]{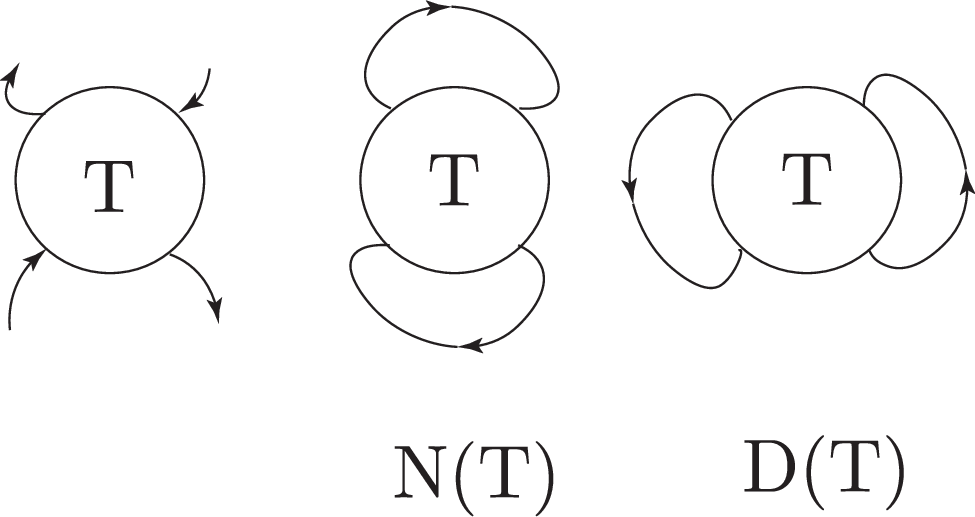}
\caption{Numerator and Denominator of a tangle}
\end{center}
\end{figure}

Let $\rm A  + B$ be the tangle sum of $\rm A$ and $\rm B$ (Figure 2). Then, the numerator $\rm N(A  + B)$ is a \textbf{knot} only if one of the numerators of $A$ and $B$ is a knot and the other is a two-component link (Figure 3).

\begin{figure}[h!]
\begin{center}
\includegraphics[scale=.3]{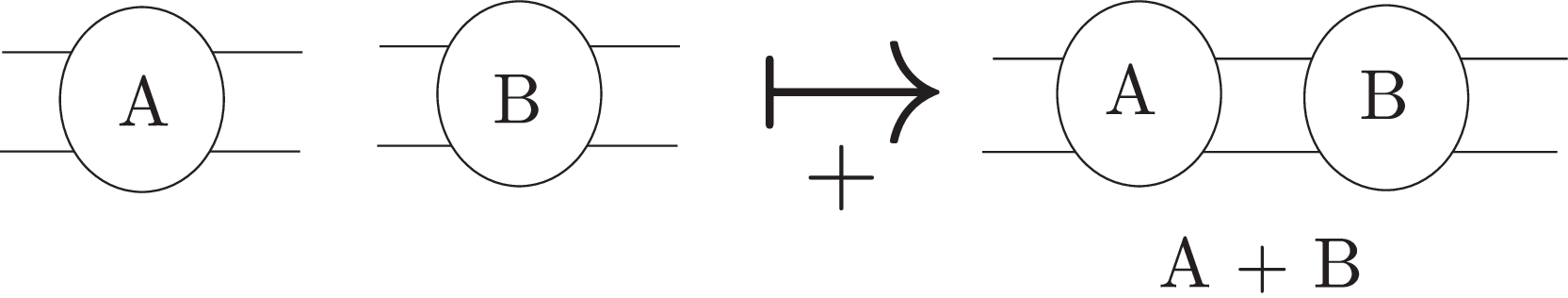}
\caption{Tangle sum $\rm A +  B $}
\end{center}
\end{figure}

\begin{figure}[h!]
\begin{center}
\includegraphics[scale=.15]{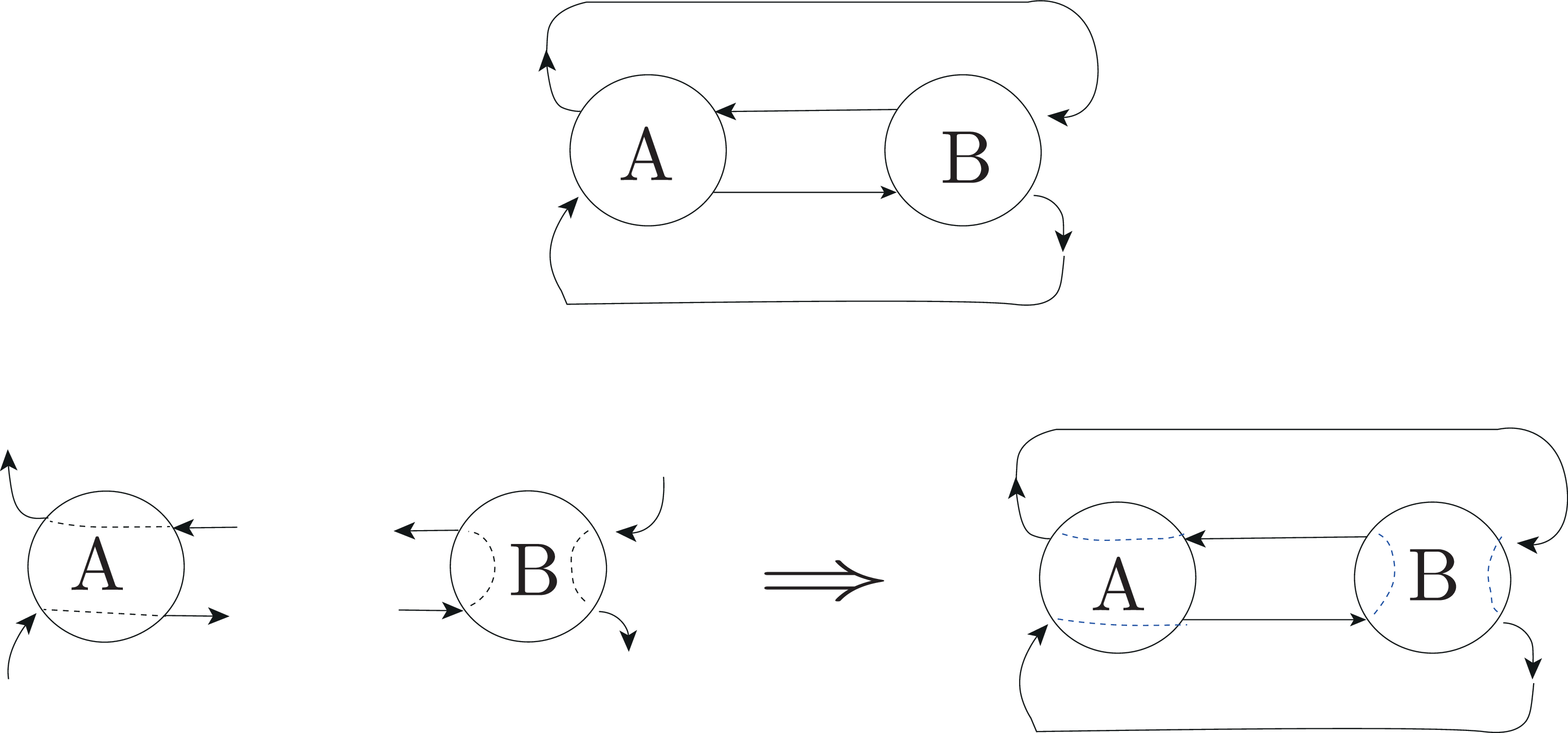}
\caption{Case $\rm N(A)$ is a link and $\rm N(B)$ is a knot}
\end{center}
\end{figure}

Given a tangle $\rm A$, let  $\nabla_{ \rm N(A)}( z)$ and $ \nabla_{ \rm D(A)}(z)$ be, respectively, the Conway polynomials of the closures $\rm N(A)$ and $\rm D(A)$.
\begin{notation}
Denote the Conway polynomial $ \nabla_{ \rm N(A)}( z)$ by ${\rm A^N}(z)$ and the Conway polynomial $\nabla_{ \rm D(A)}(z)$ by ${\rm A^D}( z)$.
\end{notation}
Let ${\cal L}(\mathbb R^3)$ be the set of Conway skeins of oriented links in $\mathbb R^3$, which consists of all formal linear combinations of the isotopy classes of oriented links in $\mathbb R^3$ with coefficients in ${\mathbb Z}[z]$ that satisfy the Conway skein relation and the split-circle
relation: adjoining a disjoint trivial circle in a ball disjoint from a
nonempty diagram gives zero.\\
Let ${\cal L}(B^{(4)})$ be the Conway skein set of marked 4-tangles which consists of all formal linear combinations of isotopy classes of tangles with coefficients $ \in {\mathbb Z}[z]$ subject to the Conway skein relation and the split-circle relation.\\ 
Every expression in ${\cal L}(B^{(4)})$ is of the form $p_0(z) \,\, T_0 + p_{\infty}(z) \,\, T_{\infty}$ where $p_0(z)$ and $p_{\infty}(z)$ are polynomials $ \in {\mathbb Z}[z]$ and where $T_0$ and $T_{\infty}$ are the generators of ${\cal L}(B^{(4)})$ (Fig. 4).
\begin{figure}[h!]
\begin{center}
\includegraphics[scale=.2]{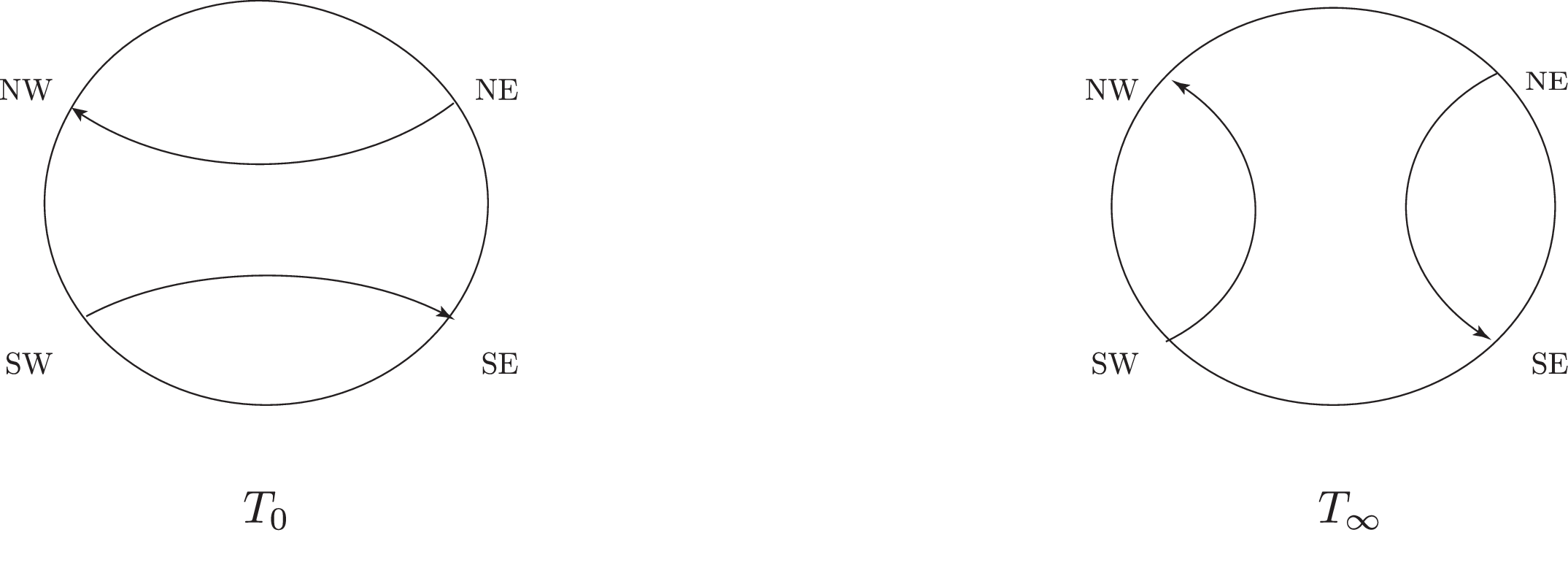}
\caption{The generators of ${\cal L}(B^{(4)})$ }
\end{center}
\end{figure}
Let $L$ be an oriented link such that $L$ is the numerator of the tangle sum $\rm A + \rm B$.
The expressions $\tau_{\rm A}$ and $\tau_{\rm B}$ in ${\cal L}(B^{(4)})$ of $\rm A$ and $\rm B$ take the form
$$\tau_{\rm A} = a_0(z) T_0 + a_{\infty}(z) T_{\infty}$$
and
$$\tau_{\rm B} = b_0(z) T_0 + b_{\infty}(z) T_{\infty}$$
Thus, we have:
 \begin{proposition}
The decomposition of $L$ into tangles $\rm A$ and $\rm B$ induces a bilinear map 
\begin{align}
{\cal L}(B^{(4)}) \,  \times \,   {\cal L}(B^{(4)}) &\rightarrow {\cal L}({\mathbb R^3})  \nonumber \\
(\tau_{\rm A}, \tau_{\rm B}) &\mapsto  \big( a_0(z) b_{\infty}(z) + a_{\infty}(z) b_0(z) \big) \, 0_1 
\end{align}
where $0_1$ is the trivial loop in ${\cal L}({\mathbb R^3})$.
\end{proposition}
\begin{proof}
 Since the closures ${\rm N} (T_0 \,+\,T_0)$ and ${\rm N} (T_{\infty} \,+ \,T_{\infty})$ give rise to the trivial two-component  $0^2_1$, and since the skein process maps the unlink $0^k_1$ (where $k \geq 2$) to 0, their contribution to the Conway polynomial is zero. 
 \end{proof}
 
 The Conway's fraction formula is:
\begin{proposition} (Conway)
\begin{equation}
\rm (A+B)^N (\it z)=\rm {A^N(\it z)} \rm {B^D(\it z)} + \rm {A^D(\it z)}  \rm {B^N(\it z)}
\end{equation}
\end{proposition}
 \begin{proof}
Let us define the following two evaluation functions on the numerator and the denominator, 
$$ \nabla_{ \rm N}:T\mapsto  \nabla_{ \rm N(T)}(z) \quad {\rm and}\quad  \nabla_{ \rm D}:T\mapsto  \nabla_{ \rm D(T)}(z).$$
 Let $\tau_{\rm T}= p_0(z) T_0 \,+\, p_{\infty}(z) T_{\infty}$ be an element of $ {\cal L}(B^{(4)})$.\\
 The function $ \nabla_{ \rm N}$ comes from the map ${\cal L}(B^{(4)}) \rightarrow {\cal L}({\mathbb R^3})$
where
$$\tau_{\rm T}  \mapsto  p_{\infty}(z)\, 0_1$$
and $ \nabla_{ \rm D}$  comes from the map ${\cal L}(B^{(4)}) \rightarrow {\cal L}({\mathbb R^3})$ where 
$$\tau_{\rm T} \mapsto  p_{0}(z)\, 0_1$$

Therefore, the Conway polynomial $ \nabla_{ \rm N(A \,+\, B)}( z)$ of $\rm N (A+B)$ is expressed as
 \begin{equation}
 \rm (A+B)^N (\it z) =a_0(z) \, b_\infty(z) + a_\infty(z) \, b_0(z) =\rm {A^N(\it z)} \rm {B^D(\it z)} + \rm {A^D(\it z)}  \rm {B^N(\it z)} 
  \end{equation}
\end{proof}

\section{ASP Projections}
\begin{figure}[h!]
\begin{center}
\includegraphics[scale=.4]{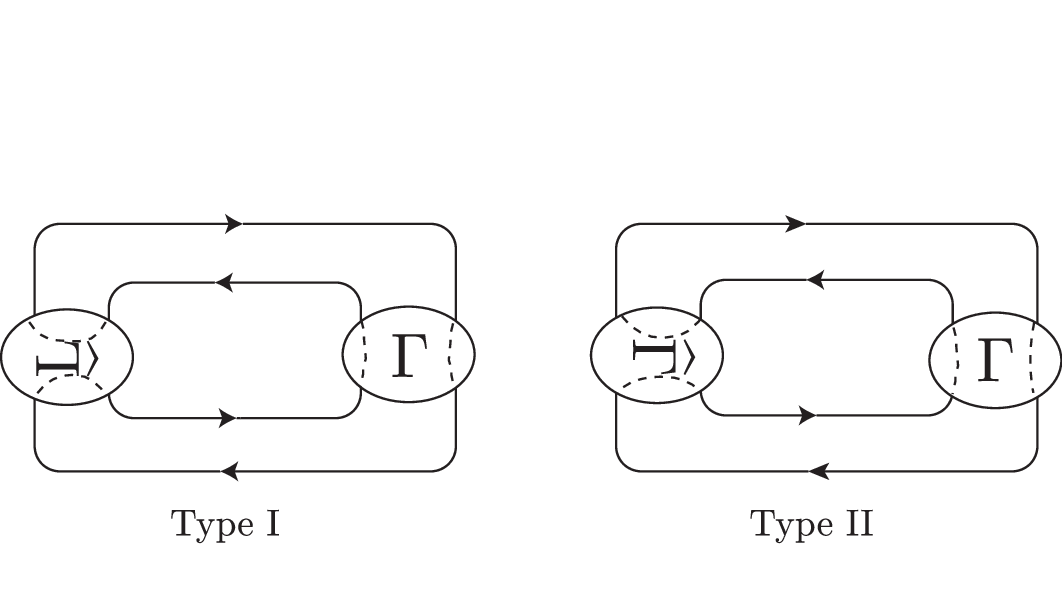}
\caption{ASP Projections}
\end{center}
\end{figure}

\begin{definition}
(1) A knot $K$ is \textbf{+amphichiral} if there exists a homeomorphism $\phi: (S^3, K) \rightarrow (S^3,K)$ that reverses the orientation of $S^3$ while preserving the orientation of $K$.

(2) A knot $K$ is negatively amphichiral (\textbf{-amphichiral}) if there is a homeomorphism of $(S^3,K)$ reversing the orientations of both $S^3$ and $K$. Throughout this work, a strongly negative amphichiral knot $(K,\rho)$ is equipped with a smooth involution $\rho$ whose fixed-point set consists of two points of $K$. 

\end{definition}

Let $K$ be a hyperbolic $+$amphichiral knot. Then $K$ is isotopic to a knot $K^*$ that is invariant under the action of a twisted rotation  $h_m$ (that is, the composition of a rotation of order $m$ and the reflection across a plane orthogonal to the axis of rotation ) (see Section 2 \cite{eqw2}).

\begin{definition}
A projection $\Pi$ of a $\pm$amphichiral knot $K$ on $S^2$ in the ambient space $\mathbb {R}^3$ makes the amphichirality of $K$ visible if $\Pi$ is invariant by a twisted rotation such that the mirror plane of the reflection $R_e$ is the projection plane $S^2$.
\end{definition}

Let $\Pi$ be a projection of a knot $K$ that is the numerator of a tangle sum $\widetilde \Gamma \,+ \, \Gamma$ such that
the left tangle $\widetilde \Gamma$ is described as one of the two cases described in Fig. 5. These Type I and Type II projections are called \textbf{ASP projections} and the knots corresponding to them are called  ASP knots (of Type I or Type II). 

\textbf{Explanations regarding Fig. 5}

1) $\widehat{\Gamma}$ denotes the image of the tangle $\Gamma$ under the reflection $R_e$ across the projection plane (that is $\widehat{\Gamma}$ is obtained from $\Gamma$ by inverting all crossings),

2) in the Type II projection, the left tangle which we will denote by $\widetilde\Gamma$, is obtained from the right tangle, $\Gamma$, by a rotation by an angle $-{\pi \over 2}$ about an axis orthogonal to the projection plane, followed by a reflection $R_e$ across the projection plane. 

3) in a Type I projection, the left tangle $\widetilde\Gamma$ is obtained from the right tangle $\Gamma$ by applying  
the following three operations:
\\
i) a rotation by an angle of $-{\pi \over 2}$ about an axis orthogonal to the projection plane;
\\
ii) a rotation by an angle $\pi$ about an axis lying in the projection plane; and \\
iii) a reflection across the projection plane.
When the required symmetry of the tangle is visible without flypes, the Type I projection is invariant under a twisted rotation of order four (see [9, Remark 4.2]).

The ASP projections predominate for instance in the study of visibility of the amphichirality for alternating knots (\cite{eqw} and \cite{eqw2}).

\begin{remark} \textbf{On the class of alternating knots}.\\
Let $K$ be an alternating prime $\pm$amphichiral knot. Let us consider the decomposition of $\Pi$ - a minimal projection of $K$ - into jewels and twisted band diagrams, as initiated by \cite{bosi}. This gives rise to a structure tree ${\cal T} (K)$.\\
Assume that the fixed point of the automorphism on ${\cal T} (K)$ induced by the amphichirality symmetry represents an invariant Conway circle $\gamma$. Consequently, under this hypothesis regarding $K$, we obtain the following result:
\begin{proposition} (Theorem 6.1 in \cite{eqw})
 $K$ admits an ASP projection that is alternating. 
\end{proposition}

By using the Flyping Conjecture \cite{meth}, we have the visibility of prime alternating $-$amphichiral knots (\cite{eqw}):

\begin{theorem} Let $K$ be an alternating prime negatively amphichiral knot. Then there exists a minimal  projection $\Pi$ of $K$ into $ S^2 \subset S^3$ and an involution $\rho: S^3 \rightarrow S^3$
such that:\\
1) $\rho$ reverses the orientation of $S^3$\\
2) $\rho(S^2) =S^2$\\
3) $\rho (\Pi)= \Pi $; and\\
4) $\rho$ has two fixed points on $\Pi$ and therefore, reverses the orientation of $\Pi$.

Moreover, if $K$ has the ASP property, $K$ has a Type II projection that is alternating.
\end{theorem}
\end{remark}

\subsection{The Conway Polynomial of the ASP Projections}
Consider the ASP projections described in Figure 5. 

(a) The Type II projection is the numerator of the tangle sum $\widetilde \Gamma  +  \Gamma$. Since one of the closures of $\Gamma$ is a knot and the other is a two-component link, assume without loss of generality that $\rm N (\Gamma)$ is a knot $k_\rho$ and $\rm D (\Gamma)$ is a two-component link $l_\rho$. Then
the closures $\rm D (\widetilde \Gamma)$ and $\rm N (\widetilde \Gamma)$ are, respectively, the knot $-\widehat{k_\rho}$ and  $-\widehat{l_\rho}$ which are the mirror images of $k_\rho$ and $l_\rho$, respectively.
Since the Conway polynomial does not distinguish a knot from its mirror image, we have
\begin{equation}
\widetilde \Gamma^{\rm D} (z)= \widehat{\Gamma}^{\rm N}(z)= {\Gamma}^{\rm N} (z).
\end{equation}
Since taking the mirror image of a two-component link changes the sign of its Conway polynomial, we have
\begin{equation}
\widetilde \Gamma^{\rm N} (z)= \widehat{\Gamma}^{\rm D}(z) = - \Gamma^{\rm D}(z)
\end{equation}
The equation 
$\rm (A+B)^N =\rm {A^N} \rm {B^D} + \rm {A^D}  \rm {B^N}$ (3)
where
$\rm A=\widetilde \Gamma$ and $\rm B= \Gamma$,
gives
\begin{equation}
(\widetilde\Gamma \, +\, \Gamma)^{\rm N} = \widetilde\Gamma^{\rm N} {\Gamma}^{\rm D}+ \widetilde\Gamma^{\rm D}  {\Gamma}^{\rm N}.
\end{equation}
Let $k$ and $\ell$ denote the knot closure and the two-component closure
of $\Gamma$, respectively. Since $\nabla_k$ is even and $\nabla_\ell$
is odd, the two possible endpoint pairings give the same formula
\[
  \nabla_K(z)=\nabla_k(z)^2-\nabla_\ell(z)^2
    = F_\Gamma(z)F_\Gamma(-z),\qquad
  F_\Gamma(z)=\nabla_{N(\Gamma)}(z)+\nabla_{D(\Gamma)}(z).
\]
Therefore, in the case where $\rm N (\Gamma)$ is a knot and $\rm D (\Gamma)$ is a two-component link, by (5), (6) and (7), the Conway polynomial $\nabla _K(z)$ is:
\begin{align}
\nabla _K (z)=& (\Gamma^{\rm N})^2(z) - (\Gamma^{\rm D})^2(z) = \big(\Gamma^{\rm N}(z) + \Gamma^{\rm D} (z) \big) \big(\Gamma^{\rm N}(z) - \Gamma^{\rm D}(z)\big)
\end{align}
(b) Let $(K', \phi)$ be a + amphichiral knot equipped with a Type I projection (Figure 5).  By Equation (3), we deduce that the Conway polynomial
\begin{equation} 
\nabla_{K'}(z)=\nabla_k(z)^2-\nabla_\ell(z)^2
               =F_\Gamma(z)F_\Gamma(-z).
\end{equation}
In fact, the  ASP knot of Type I is a mutant of the ASP knot of Type II.

\begin{question}
Let \((K,\rho)\) be a directed SNA knot with a Type II projection, and let \(\Gamma\) be its right primary tangle. Set \(f(z)=\Gamma_N(z)+\Gamma_D(z)\). By Equation (8), we have
\begin{equation}
\nabla_K(z)=f(z)f(-z).
\end{equation}
Is \(f(z)\) the half-Conway polynomial of \((K,\rho)\) defined by Boyle and Chen [1]?
\end{question}

\begin{answer}
(a) If the decomposition of the Conway polynomial  $\nabla_K(z)$ of an SNA knot $(K, \rho)$ into $g(z) g(-z)$ is unique, we can conclude that the polynomial $g(z)$ is indeed the half-Conway polynomial. However, the factorization of the Conway polynomial may not be unique as shown by the following example:

\begin{example} (Example 8.1 in \cite{boch})
Consider the SNA  knot $K= 12a{\rm 435}$ shown in Figure 6. The Conway polynomial is
$$\nabla_K(z)=(1-z)^2 (1+z)^2 (1+z^2)^2$$
With \(f(0)=1\), the possible factors \(f(z)\), up to replacing \(z\) by \(-z\), are the following
 \begin{equation}
 \begin{cases}
  either\\
  (1-z) (1+z) (1+z^2)=1-z^4 \qquad \qquad  \quad \quad \,(a) \\
  or \\
 (1+z)^2 (1+z^2)= 1+2z+2z^2+2z^3+z^4 \, \,\quad (b)
 \end{cases}
 \end{equation}
 Since the decomposition of $\nabla_K(z)$ into $f(z) f(-z)$ is not unique, we cannot determine by algebra which polynomial corresponds to the half-Conway polynomial $\nabla_{K,\rho} (z)$.
 \end{example}
 \begin{figure}[h!]
\begin{center}
\includegraphics[scale=.3]{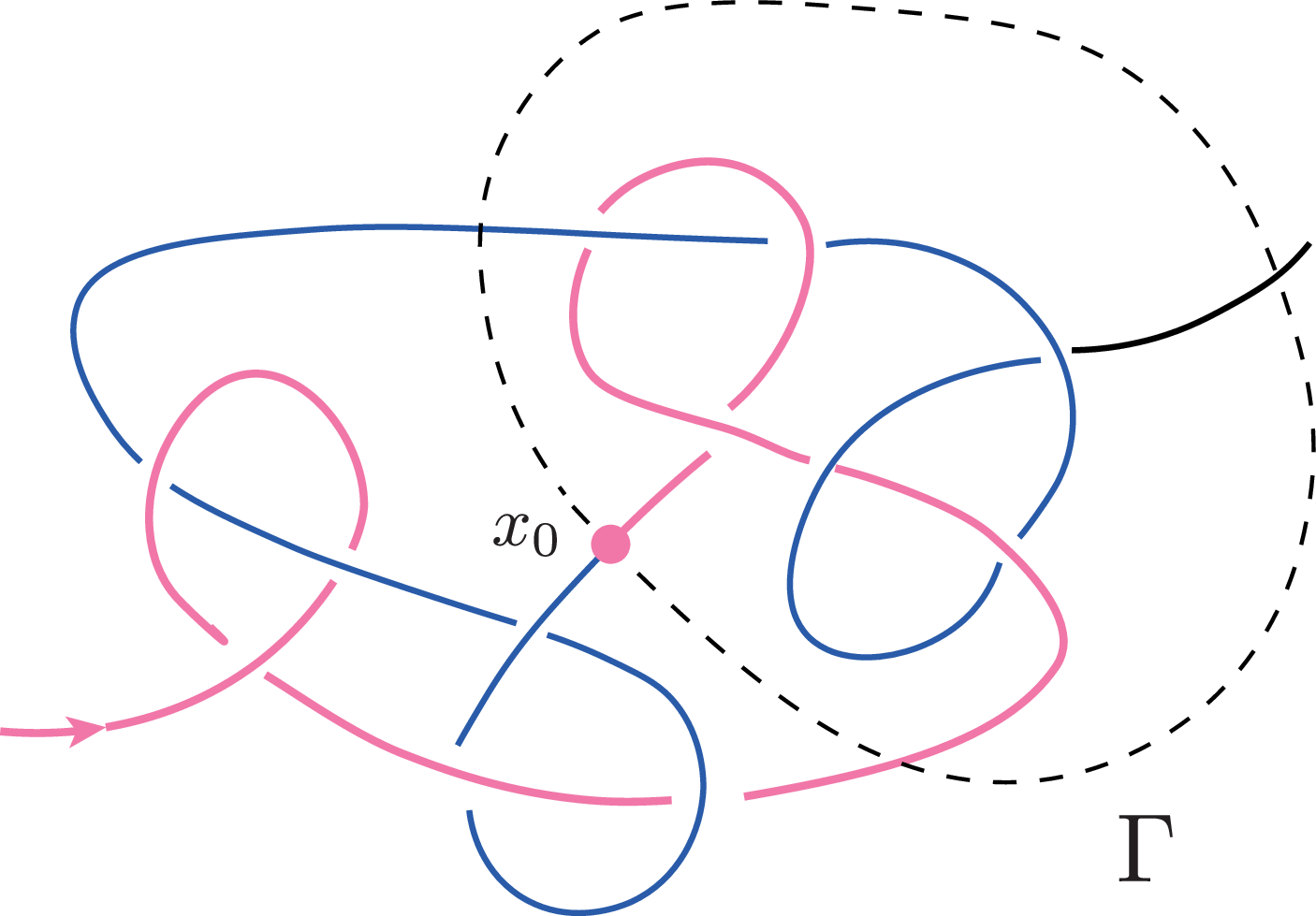}
\caption{$12a{\rm 435}$ with a Type II Projection}
\end{center}
\end{figure}

(b) We will show that if \((K,\rho)\) is a directed SNA knot with a Type II projection and \(\Gamma\) is its right primary tangle, then \(\nabla_{K,\rho}(z)=\Gamma^N(z)+\Gamma^D(z)\).
 \end{answer}
 
  \section {The primary tangle and the half-Conway polynomial}

\subsection{Symmetric Diagrams and Half-linking Number}
Note that all strongly negative amphichiral involutions on $S^3$ are conjugate in the diffeomorphism group $\rm{Diff}(\mathbb S^3)$. By identifying $S^3$ with $\mathbb{R}^3 \cup \{\infty\}$, the unique conjugation class representing the involution $\rho$ will be represented by the central symmetry about the origin (see \cite{boch}):
$$ x \mapsto -x \quad \forall x \in \mathbb R^3 \quad\quad {\rm and} \quad \quad \infty \mapsto \infty$$
Consequently  the two fixed points of $\rho$ are the origin and ${\infty}$.

In what follows, the involution $\rho$ is represented by the central symmetry about the origin and we use the notions and conventions introduced in \cite{boch}.

\begin{definition}
A \textbf{symmetric diagram} (\textbf{equivariant diagram}) for a strongly negative knot $(K, \rho)$ is a regular projection of $K$ onto a sphere $S^2(\subset S^3) $ that is $\rho$-invariant, along with under and over-crossing data.\\
It must contain the two fixed points of $\rho$.
\end{definition}

\begin{definition}
A direction on an SNA knot $(K, \rho)$ is a choice of a fixed point and an orientation of $K$.
\end{definition}
We place the chosen fixed point \(x_\infty\) at infinity and orient the knot from left to right. We denote the other fixed point by \(x_0\).

\textbf{Convention regarding the coloring of SNA knots}.\\

The arc that starts at $x_\infty$ and ends at the origin $x_0$ is represented by the red arc $a_r$; the arc that starts at $x_0$ and ends at $x_\infty$ is represented by the blue arc $a_b$.

\subsection{Type II Projections and Symmetric Diagrams}
Let $(K, \rho)$ be an SNA knot endowed with a Type II projection $\Pi$.  The projection $\Pi$ can be regarded as a symmetric diagram containing a Conway circle (which, by definition, intersects $\Pi$ at four points) that is invariant under the action of $\rho$. Among these four points, there are two fixed points, $x_0$ and $x_{\infty}$. As subarcs of \(K\), the red and blue arcs meet only at \(x_0\) and \(x_\infty\). \\
The projection $\Pi$ is the numerator of the sum $\widetilde \Gamma + \Gamma$ where the left tangle $\widetilde \Gamma (=\Gamma_L)$ is described in the explanations relating to Figure 5. The tangles $\Gamma_L$ and $\Gamma (=\Gamma_R)$ are $(*)$-tangles that are equivalent up to $\rho$. These two tangles are called the \textbf{primary tangles} of $\Pi$.

\begin{remark}
Let us consider the list of the symmetric diagrams of SNA knots with at most 12 crossings as presented by \cite{boch}.\\
Type II projections are easily identified by the presence of a straight line passing through the center $x_0$ of the diagram and intersecting it at two other points. This line determines the Conway circle of the projection $\Pi$, which is invariant under $\rho$.
Many of SNA knots with at most 12 crossings possess the ASP property; examples include the knots $4_1$, $6_3$, $8_3$, $8_9$, $8_{12}$, $10_{17}$.
\end{remark}
As indicated above, one of the closures of $\Gamma$ is a two-component link $l_\rho$ and the other is a knot $k_\rho$.\\
A crossing $\rm c$ is \textbf{dichromatic} if the two arcs on which appears $\rm c$ are of different colours. Otherwise, the crossing is \textbf{monochromatic}.\\
For two crossings $\rm c$ and $\rm c'$, we say that $\rm c < c'$ if $\rm c$ is encountered before $\rm c'$ when traversing $K$ in the given direction, starting from $x_\infty$. According to this convention, we assign a sign with each equivariant pair of crossings $(\rm c, \rho(c))$, denoted by $\mathbf{Sign} \big(\rm c, \rho(c)\big)$.

1) Let $(K,\rho)$ be a directed SNA knot. Choose an equivariant diagram $D$ for $K$.
If the crossing $c$ is dichromatic, then the crossing $\rho(c)$ is also dichromatic, and the equivariant pair of crossings $(c, \rho(c))$ is said to be dichromatic. \\
If $\rm c$ is monochromatic, then $\rho(\rm c)$ is also monochromatic, and the equivariant pair of crossings $\big(\rm c, \rho(c)\big)$ is said to be monochromatic. 

\subsubsection {Sign of an equivariant pair of crossings} 

 \begin{figure}[h!]
\begin{center}
\includegraphics[scale=.4]{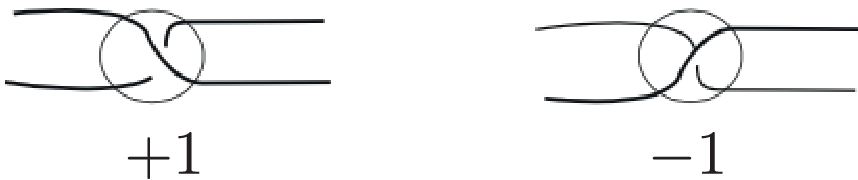} %Figure7
\caption{Standard sign of an oriented crossing. Both strands are oriented from left to right.}
\end{center}
\end{figure}

 \begin{definition}
The sign of a monochromatic and dichromatic crossing $\rm c$ is denoted by  $sign(\rm c)$.\\
If $\rm c$ is monochromatic, then its sign is defined to be $sign(\rm c)=0$.\\
If $\rm c$ is dichromatic, then $sign(\rm c)= \pm 1$ depending on the position of the upper strand relative to the lower strand as illustrated in Figure 7; it is the standard sign of a crossing:  ${\rm sign}(\rm c)=+1$ indicates that the upper strand rotates counterclockwise to align with the lower strand, while the ${\rm sign}(\rm c)=-1$ indicates that it rotates clockwise. 
\end{definition}

 \begin{definition}
 For an equivariant pair of crossings $\big(\rm c, \rho(c)\big)$, the function $\mathbf{Sign} \big(\rm c, \rho(c)\big)$ is defined as follows:\\
$\bullet$ if $\big(\rm c, \rho(c)\big)$ is monochromatic, then  $\mathbf{Sign} \big(\rm c, \rho(c)\big)=0$.\\
$\bullet$ if $(\rm c, \rho(c))$ is dichromatic, then:
\begin{equation}
\mathbf{Sign}\big(\rm c, \rho(c)\big) =
 \begin{cases}
&\text {${\rm sign}\, (\rm c)$ \quad \, if \quad $\rm c > \rho(c) $}\\
&\text {${\rm sign}\,{ \rho(\rm c)}$ \quad if \quad $ \rm c < \rho(c) $}
\end{cases}       
\end{equation}
\end{definition}

\begin{figure}[h!]
\begin{center}
\includegraphics[scale=.2]{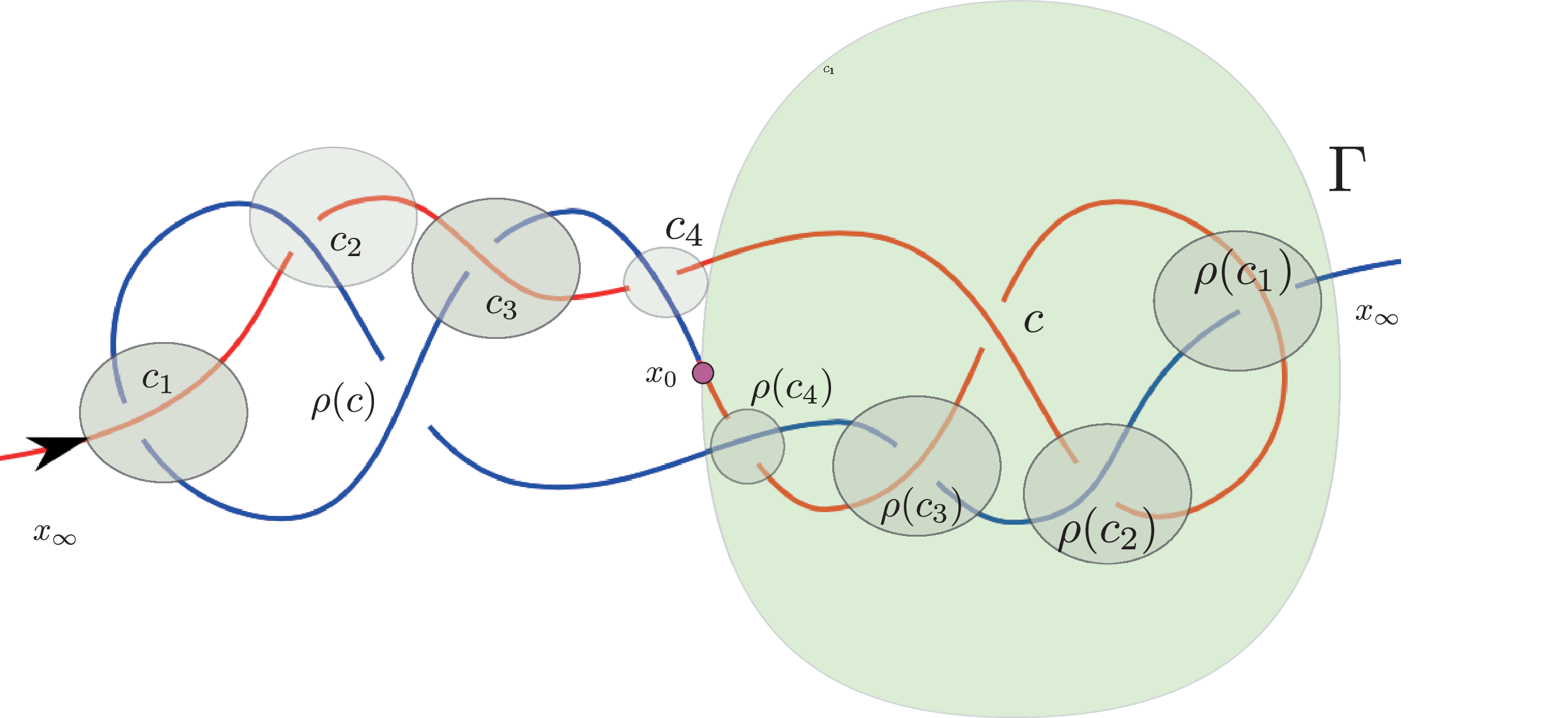} 
\caption{ A Type II projection of the knot $10_{43}$ with the primary tangle $\Gamma$.}
\end{center}
\end{figure}
\subsection{The half-linking number}
\begin{definition}
Let $\Pi$ be an equivariant diagram for a directed SNA knot $(K,\rho)$. The half-linking number $h(\Pi)$ of $\Pi$ is then defined by Boyle and Chen as
\begin{equation}
h(\Pi)= {\frac{1}{2}} \sum \mathbf{Sign}\big(c, \rho(c) \big)
\end{equation}
where the sum ranges over all the equivariant crossing pairs $\big(c, \rho(c) \big)$. Since the equivariant pairs of monochromatic crossings do not contribute to this sum, the definition of the half-linking number takes into account only equivariant pairs of dichromatic crossings. 
\end{definition}
As shown in (\cite{boch}, Theorem 3.6 and Proposition 3.7), $h(\Pi)$ does not depend on the choice of the equivariant diagram $\Pi$; the half-linking number $h(K)$ of an SNA knot $(K, \rho)$ is then defined as :
\begin{equation}
h(K)=h(\Pi)
\end{equation}
\subsection {The half-linking number of a Type II projection}

\begin{proposition}  
Let $(K, \rho)$ be a directed SNA knot, equipped with a Type II projection $\Pi$ that is an equivariant diagram. Let $\Gamma_R$ be the right primary tangle whose two-component closure $l_\rho=(k_1,k_2)$  has a linking number ${\rm lk}(k_1,k_2)$.  We have:
\begin{equation}
h(K)= {\rm lk}(k_1,k_2)
\end{equation}
\end{proposition}
\begin{proof}
Let $\Pi$ be a Type II projection where $\Gamma (=\Gamma_R)$ is the right primary tangle and $\Gamma _L$ is the left primary tangle. Half of the crossings of $\Pi$, say $c_1, \dots, c_n$, belong to $\Gamma_L$, and the other half, say $\rho(c_1), \dots, \rho(c_n)$, belong to $\Gamma$.\\ 
Since the colour changes only at \(x_0\) and \(x_\infty\), both on the boundary of \(\Gamma\), the interior of each strand of \(\Gamma\) has a single colour.\\
The two non-fixed intersection points of the Conway circle with the diagram are exchanged by $\rho$, so one lies on the red arc and the other on the blue arc. Thus, on following the red arc from $x_\infty$ to $x_0$, we traverse its left-hand portion first and its right-hand portion second. In particular, for every dichromatic pair, the right-hand crossing is encountered later and hence determines the sign of the pair.\\
Assume that $\rho(c)$ is monochromatic. This means that $\rho(c)$ corresponds either to a crossing of $k_1$ or to a crossing of $k_2$. This implies that the monochromatic crossing $\rho(c)$ does not contribute to the linking number ${\rm lk} (k_1, k_2)$. \\
It is clear that each dichromatic crossing in $\Gamma$ contributes to ${\rm lk}(k_1,k_2)$.  By the usual crossing formula for the linking number of $k_1$ and $k_2$,we have
\begin{equation}
h(\Pi)= {\frac{1}{2}} \sum \mathbf{Sign}\big(c, \rho(c) \big)= {\frac{1}{2}} \sum {\rm sign} (\rho(c_i)) = {\rm lk}(k_1,k_2)
\end{equation}
By Equation (14), we have:
$$h(K)= {\rm lk}(k_1,k_2)$$
\end{proof}

\begin{figure}[h!]
\begin{center}
\includegraphics[scale=.2]{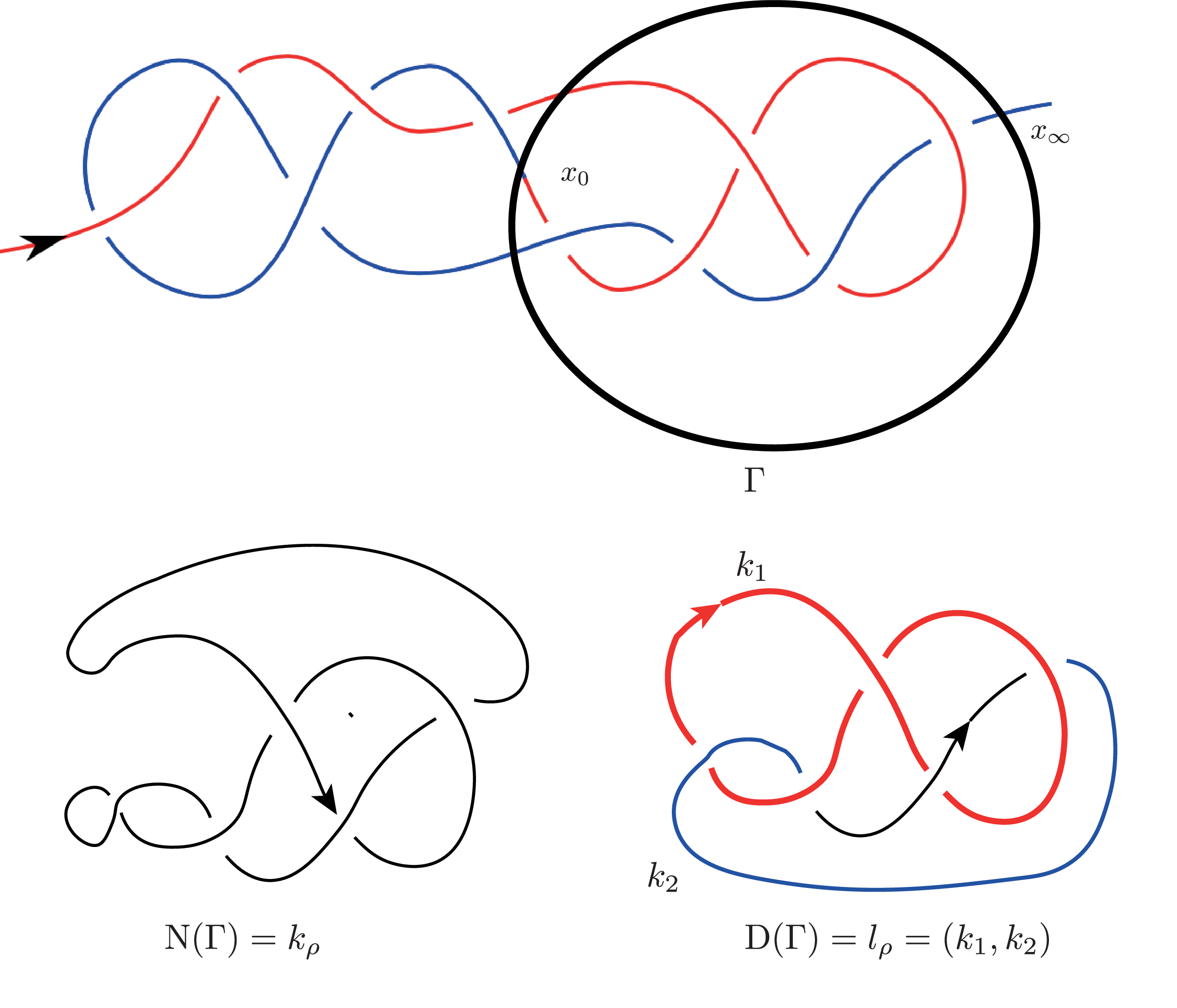} 
\caption{ The primary tangle $ \Gamma=\Gamma_R$ of $10_{43}$ with its closures $k_\rho$ and $l_\rho$}
\end{center}
\end{figure}

\begin{example} Consider the knot $10_{43}$ with the Type II projection $D$ shown in Figure 8.
Since the equivariant crossing pair $\big(\rm c, \rho(c) \big)$ is monochromatic,  we have $\mathbf{Sign} \big( c,\rho (c) \big)=0$.\\
The crossings \(\rho(c_1)\) and \(\rho(c_2)\) are negative, while \(\rho(c_3)\) and \(\rho(c_4)\) are positive. Hence \(h(10_{43})=0\).\\
\end{example}

\section {The half-Conway polynomial}
Let $(K, \rho)$ be an oriented SNA knot. Then $\rho$ is restricted to a free involution on $S^3- \nu(K)$.
 The quotient $Q=(S^3 -\nu(K))/\rho$ is a non-orientable homology circle (\cite{haka}, Lemma1). We can define the Alexander polynomial of $Q$ after choosing a generator of $H_1(Q; \mathbb Z)$ (see \cite{ka}). In the case of the quotient of an SNA knot exterior, an oriented meridian of $K$ descends to a generator of $H_1(Q; \mathbb Z)$.
The Alexander polynomial of $Q$ is then the principal generator of the first elementary ideal of $H_1(\widetilde Q; \mathbb Z)$. Here \(\widetilde Q\) is the infinite cyclic cover of \(Q\), and the deck transformation \(\tau\) gives \(H_1(\widetilde Q;\mathbb Z)\) its module structure. The orientation of $K$ specifies a generator $\tau$.
\begin{definition}
The \textbf{half-Alexander polynomial} $\Delta_{(K, \rho)}(\tau)$ of $(K,\rho)$ is the Alexander polynomial of $Q=(S^3 -\nu(K))/\rho$.\\
The polynomial $\Delta_{(K, \rho)}(\tau)$ is defined up to multiplication by a unit in $\mathbb Z [\tau, \tau^{-1}]$, which is indicated by the symbol $\doteq $.
\end{definition}
\begin{theorem} (\cite{haka}, Theorem 1)
The half-Alexander polynomial $\Delta_{(K, \rho)}(\tau)$ satisfies the following properties:\\
(1) $|\Delta_{(K, \rho)}(1)|=1$ \\
(2) $\Delta_{(K, \rho)}(\tau) \doteq \Delta_{(K, \rho)} (-\tau^{-1})$  and \\
(3) $ \Delta_{(K, \rho)}(\tau) . \Delta_{(K, \rho)}(-\tau) \doteq \Delta_{K}(\tau^2)$

\end{theorem}

Theorem 5.1 allows for the following normalization of the half-Alexander polynomial (see \cite{boch}): \\
\begin{definition}
The \textbf{half-Conway polynomial} $\nabla_{(K, \rho)}(z)$ is the unique polynomial of $z$ such that \\
(1) $\nabla_{(K, \rho)} (\tau-\tau^{-1}) \doteq  \Delta_{(K, \rho)}(\tau)$ and \\
(2) $\nabla_{(K, \rho)}(0) =1$.
\end{definition}
Consequently, the half-Alexander polynomial and the half-Conway polynomial are oriented equivariant isotopy invariants.
\begin{proposition} (\cite{boch} Proposition 4.4)
Let $(K,\rho)$ be an oriented SNA knot. Then the half-Conway polynomial $\nabla_{(K, \rho)}(z)$ satisfies
\begin{equation}
\nabla_{(K, \rho)}(z) \nabla_{(K, \rho)}(-z)= \nabla_K(z)
\end{equation}
\end{proposition}

\subsection{The (usual) Conway skein relation and the equivariant skein relation}
Let us first recall the Conway skein relation, which connects a triple of oriented links  $L_{+}$, $L_{-}$ and $L_{0}$; these have identical projections except in the vicinity of a crossing, where they appear as illustrated in Figure 10.
\begin{figure}[h!]
\begin{center}
\includegraphics[scale=.2]{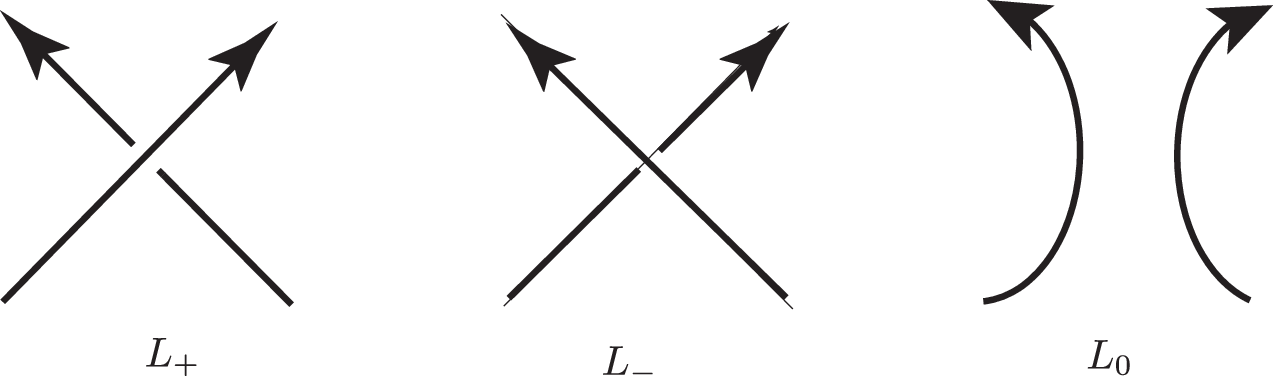}
\caption{Triple $L_{+}$, $L_{-}$ and $L_{0}$}
\end{center}
\end{figure}
The operation $L_{+}  \leftrightarrow L_{-}$ is obtained by switching the crossing and the operation $L_{\pm} \rightarrow L_0$ corresponds to resolving the crossing. The Conway polynomials of the links $L_{+}$, $L_{-}$ and $L_{0}$ satisfy the (usual) Conway skein relation:
\begin{align}
\nabla_{L_+}(z)-\nabla_{L_-}(z)=z\,\nabla_{L_0}(z).
\end{align}

For SNA knots, the equivariant skein relation is established among equivariant skein triples, which are defined as shown in Fig. 11:
\begin{figure} [h!]
\begin{center}
\includegraphics[scale=.15]{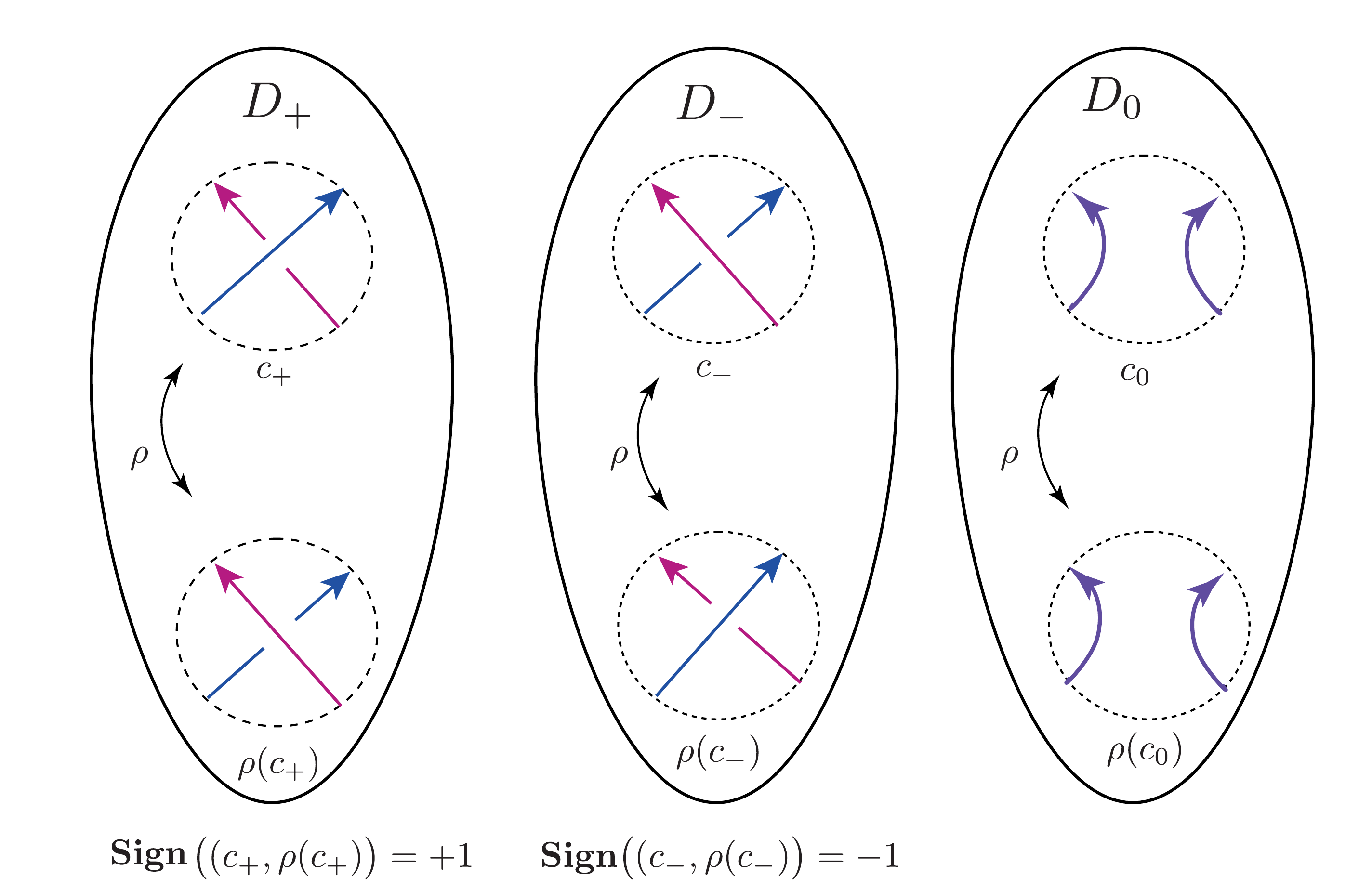}
\caption{Equivariant skein triple \(D_+,D_-,D_0\), where \(c_\varepsilon>\rho(c_\varepsilon)\) for \(\varepsilon=\pm\).}
\end{center}
\end{figure}

\begin{definition} 
An \textbf{equivariant skein triple} consists of three directed strongly
negative amphichiral knots $K_+, K_-, K_0$ admitting equivariant diagrams
$D_+, D_-, D_0$ that agree outside the same pair of disjoint disks
$B$ and $\rho(B)$ exchanged by the involution.
Inside these disks, $D_+$ contains a positive dichromatic crossing pair,
$D_-$ is obtained by switching both crossings, and $D_0$ is obtained
by taking the oriented smoothing at both crossings. \\
\end{definition}

Boyle and Chen prove the following equivariant skein relation:
\begin{theorem} (\cite{boch} Theorem 1.1 ).
The half-Conway polynomial (which is the {\rm unique} polynomial related to the half-Alexander polynomial)  satisfies the following equivariant skein relation:
\begin{equation}
\nabla_{(K_+, \rho)}(z) -\nabla_{(K_-, \rho)}(z) =z\nabla_{(K_0, \rho)}(z)
\end{equation}
where $K_+$, $K_-$ and $K_0$ are an equivariant skein triple as defined in Definition 5.3.
\end{theorem}
and
the following corollary:

\begin{corollary} (\cite{boch} Corollary 1.5)
Let $(K, \rho)$ be an oriented SNA knot. Then the coefficient of $z$ in the half-Conway polynomial $\nabla_{(K, \rho)}(z)$ is equal to the half-linking number $h(K)$.
\end{corollary} 

\subsection{ Strongly negative amphichiral knots and Type II projections}

Let $(K,\rho)$ be an SNA knot endowed with a Type II projection $\Pi$. Let $\Gamma$ be the right primary tangle with closures $\rm D(\Gamma)$ and $\rm N(\Gamma)$. \\
As indicated above, the primary tangle plays a central role in the restitution of the knot $(K, \rho)$. The tangle $\Gamma$ can be viewed as the quotient tangle obtained from the involution $\rho$ (with the two fixed points of $\rho$ on $\partial \Gamma \cap \Pi$). 
\begin{proposition}
Let $F_\Gamma(z)$ be the sum
\begin{equation}
F_\Gamma(z)=\Gamma^{\rm D} (z) + \Gamma^{\rm N} (z)
\end{equation}
Then $F_\Gamma(z)$ is an isotopy invariant of the tangle $\Gamma$ that satisfies the Conway skein relation and the condition $F_\Gamma (0) =1$.  
\end{proposition}

\begin{proof}
Without loss of generality, assume that \textbf{the numerator $\rm N (\Gamma)$ is a knot $k_\rho$ and  $\rm D (\Gamma)$ is a two-component link $l_\rho$}.\\
Since the Conway polynomials $\Gamma^{\rm D} (z) $ and $\Gamma^{\rm N} (z)$ satisfy
\begin{equation}
\begin{cases}
\Gamma^{\rm N} (0) =1 \qquad and \\
\Gamma^{\rm D} (0) =0.
 \end{cases}
\end{equation}
The polynomial $F_\Gamma(z)$ therefore satisfies the condition:
\begin{equation}
F_\Gamma(0)=\Gamma^{\rm D} (0) +\Gamma^{\rm N} (0)=1
\end{equation}
Since $\Gamma^{\rm N} (z) $ and $\Gamma^{\rm D} (z)$ are Conway polynomials, they satisfy the Conway skein relation which connects the Conway polynomials of $\rm N (\Gamma)_+$, $\rm N (\Gamma)_-$ and $\rm N (\Gamma)_0$ as well as the skein relation linking the Conway polynomials of $\rm D (\Gamma)_+$, $\rm D (\Gamma)_-$ and $\rm D (\Gamma)_0$.
Since the polynomial $F_\Gamma(z)$ is the sum
$\Gamma^{\rm D} (z) + \Gamma^{\rm N} (z)$, $F_\Gamma(z)$ also satisfies the Conway skein relation.
\end{proof}
%Before stating the main result, let us recall some background set up by Boyle and Chen in the axiomatic approach of the half-Conway polynomial.
Our computational result for Type II projections is stated as follows:
\begin{theorem}
Let $(K, \rho)$ be an SNA knot equipped with a Type II projection $\Pi$. Let $\Gamma$ be the right primary tangle of $\Pi$ with the orientation convention of Sections 4.1 and 4.4. Let $\Gamma^{\rm N}(z) $ and $\Gamma^{\rm D}(z)$ denote the Conway polynomials of the closures $\rm N(\Gamma)$ and $\rm D(\Gamma)$ of $\Gamma$. Then
\begin{equation}
\nabla_{(K, \rho)} (z)= \Gamma^{\rm N}(z)  + \Gamma^{\rm D}(z)
\end{equation}
\end{theorem}

\begin{proof}
Consider a dichromatic crossing pair and let $c$ be its representative in the right primary tangle $\Gamma$. As observed in the proof of Proposition 4.1, the sign of the pair is the ordinary sign of $c$. Thus the equivariant skein triple $K_+,K_-,K_0$ restricts in the right primary tangle to the ordinary oriented skein triple $\Gamma_+,\Gamma_-,\Gamma_0$, with the same $+$ and $-$ labels. Closing each tangle by the numerator arcs gives an ordinary skein triple of oriented links, and so does closing by the denominator arcs. Adding the two Conway skein relations gives
\begin{equation}
F_{\Gamma_+}- F_{\Gamma_-}=z F_{\Gamma_0}
\end{equation}

Consequently, at each dichromatic crossing pair, $F_\Gamma(z)$ satisfies the same skein relation as the half-Conway polynomial of Boyle and Chen. Here and throughout the argument, $\Gamma$ denotes the right primary tangle, with the orientation convention of Sections 4.1 and 4.4.

We use the skein reduction described by Boyle and Chen immediately after their Remark 4.7. At a dichromatic crossing of $\Gamma$, the two strands involved are distinct. Switching the crossing preserves both strands, while the oriented smoothing reconnects them into two properly embedded arcs with the same four boundary points. In particular, the smoothing creates no closed component in the tangle. Performing the corresponding operation in the other half of the diagram preserves the property of Type II projection. Thus equation (24) applies at each step of the reduction.

We call a diagram \textbf{terminal} if the red arc passes over the blue arc at every dichromatic crossing. Let \(D_\Omega\) be such a diagram representing \((K_\Omega,\rho)\), and let \(\Gamma_\Omega\) be its right primary tangle. Denote
the knot closure and the two-component closure of $\Gamma_\Omega$ by
$k_\Omega$ and $\ell_\Omega$, respectively. In the diagram of $\ell_{\Omega}$, each strand is closed separately, and the closing arcs introduce no crossings. Hence the red component passes over the blue component at every crossing between them. The two components can therefore be separated by a plane, so $\ell_{\Omega}$ is split and $\nabla_{\ell_{\Omega}}(z)=0$. It follows that $F_{\Gamma_{\Omega}}(z)=\nabla_{k_{\Omega}}(z).$
Now apply the factorization of Section 3.1 to this terminal diagram. It gives
\begin{equation}
\nabla_{K_{\Omega}}(z)=\nabla_{k_{\Omega}}(z)^2-\nabla_{\ell_{\Omega}}(z)^2=\nabla_{k_{\Omega}}(z)^2.
\end{equation}
On the other hand, the terminal diagram represents $J\#\overline J$ with the involution exchanging the two summands. Its half-Conway polynomial is $\nabla_J(z)$ by Proposition 4.5 of Boyle and Chen. By multiplicativity of the ordinary Conway polynomial under connected sum operation and its invariance under the mirror reflection of a knot, we also have
\begin{equation}
\nabla_{K_{\Omega}}(z)=\nabla_J(z)\nabla_{\overline J}(z)=\nabla_J(z)^2.
\end{equation}
Thus $\nabla_{k_{\Omega}}(z)^2=\nabla_J(z)^2$. Since both polynomials have constant term $1$, we obtain $\nabla_{k_{\Omega}}(z)=\nabla_J(z)$. This proves that $F_{\Gamma_{\Omega}}(z)=\nabla_{(K_{\Omega},\rho)} (z)$ on every terminal diagram.

The two polynomials agree at every leaf of the skein reduction and satisfy the same relation at every preceding step. They therefore agree on the original Type II projection, as claimed.

\end{proof}

Combining Proposition 5.1 with Theorem 5.3 gives the following corollary. 

\begin{corollary}
For a Type II projection with right primary tangle $\Gamma$, the Conway polynomial of $K$ satisfies
\begin{equation}
\nabla _K (z)= F_\Gamma (z) F_\Gamma (-z)= \bigg(\Gamma^{\rm D}(z) + \Gamma^{\rm N} (z) \bigg) \bigg(\Gamma^{\rm D}(-z) + \Gamma^{\rm N}(-z)\bigg)
\end{equation}
\end{corollary}

\textbf{Applications.}
Let us go back to the knot $K=12_{a_{435}} $ in Example 3.1. Consider the right primary tangle $\Gamma$. 

\begin{figure} [h!]
\begin{center}
\includegraphics[scale=.4]{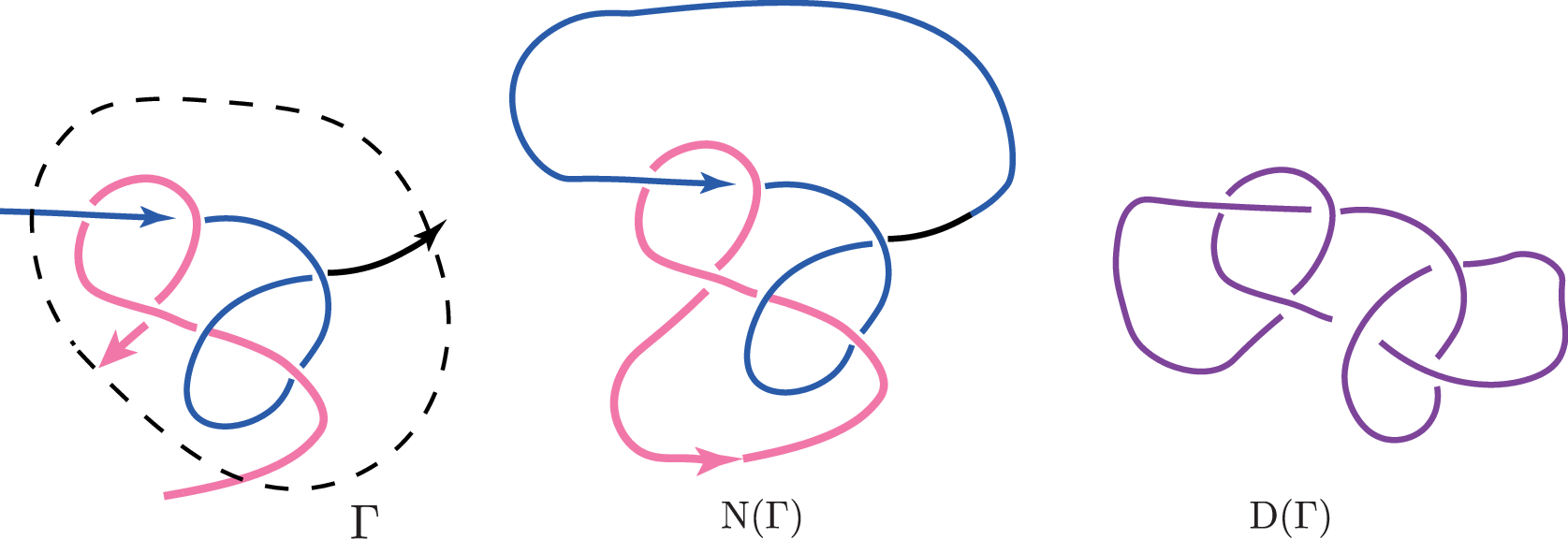}
\caption{ The primary tangle $\Gamma$ and its two closures}
\end{center}
\end{figure}

We can derive the half-Conway polynomial $\nabla _{(K, \rho)}(z)$ by Equation (23) of Theorem 5.3: $$\nabla_{(K, \rho)} (z)= \Gamma^{\rm N}(z)  + \Gamma^{\rm D}(z)$$ 
Since $\Gamma^{\rm N}(z)=2z + 2z^3$ and $\Gamma^{\rm D}(z)=(1+z^2)^2=1+2z^2+z^4$, we have:
\begin{equation}
\nabla _{(K, \rho)}(z)=1+2z+2z^2+2z^3+z^4
\end{equation}
Another method for determining the half-Conway polynomial of $12_{a_{435}} $ consists of examining the factorization of the Conway polynomial $\nabla_{12a_{435}} (z)$ (see Example 3.1) as presented in \cite{boch}. Since
 the linking number ${\rm lk} (k_1,k_2)= 2$ where $k_1$ and $k_2$ constitute the 2-component closure of  $\Gamma$, Corollary 5.1 
implies that the half-Conway polynomial must be of the form given by Equation (28).

\section*{Acknowledgements}

During the preparation of this article, we used ChatGPT to help with drafting and revision.

\end{document}